\documentclass[11pt]{amsart}
\usepackage{amssymb,amsmath}
\usepackage[margin=1.1in]{geometry}
\usepackage{hyperref}

\newtheorem{theorem}{Theorem}
\newtheorem{lemma}[theorem]{Lemma}
\newtheorem{proposition}[theorem]{Proposition}

\theoremstyle{remark}
\newtheorem{remark}[theorem]{Remark}

\title[Strict partitions of maximal projective degree]{The limit shape of strict partitions of maximal projective degree,\\ and of random shifted diagrams}
\author{Mayeul Degans}
\date{December 2026}

\begin{document}

\begin{abstract}
For a strict partition $\lambda$ of $n$ let $g_\lambda$ be the number of standard shifted tableaux of shape $\lambda$. Bernstein, Henke and Regev (2007) conjectured
that the strict partitions maximizing $2^{n-\ell(\lambda)}g_\lambda^2$, and possibly those maximizing $g_\lambda$, have a limit shape after scaling by $\sqrt n$:
half of the Logan--Shepp--Vershik--Kerov shape, cut along the diagonal. We prove this, for both functions and for the degree $2^{\lfloor(n-\ell(\lambda))/2\rfloor}g_\lambda$ of the corresponding
spin characters of the symmetric group. The same argument determines the limit shapes of random strict partitions under the six weightings $1$, $g_\lambda$, $g_\lambda^2$,
$c_\lambda$, $g_\lambda c_\lambda$, $g_\lambda^2c_\lambda$, where $c_\lambda=2^{n-\ell(\lambda)}$, as asked in Problem~5 of Worley's notebook of open problems on tableaux.
There are three shapes: every weighting involving $g_\lambda$ gives the half Logan--Shepp--Vershik--Kerov shape, while $1$ and $c_\lambda$ give two shapes of Vershik type.
The proofs combine an identity of Bernstein--Henke--Regev, which expresses $g_\lambda^2$ through the number of standard tableaux of a doubled diagram, with the
classical hook-integral asymptotics.
\end{abstract}

\maketitle

\section{Results}

\subsection{Notation}
A strict partition $\lambda=(\lambda_1>\dots>\lambda_\ell>0)$ of $n$, written $\lambda\in SP_n$, is drawn as a shifted diagram: row $i$ consists of the cells
$(i,i),(i,i+1),\dots,(i,i+\lambda_i-1)$. Let $g_\lambda$ be the number of standard shifted tableaux of shape $\lambda$ and $c_\lambda=2^{n-\ell(\lambda)}$.
By Schur's theorem, $g_\lambda=\frac{n!}{\prod_i\lambda_i!}\prod_{i<j}\frac{\lambda_i-\lambda_j}{\lambda_i+\lambda_j}$ and $\sum_{\lambda\in SP_n}c_\lambda g_\lambda^2=n!$ \cite[III.8]{M}.
We describe the shape of $\lambda$ by its scaled row-count function
\[
  F_\lambda(t)=\frac{1}{\sqrt n}\,\#\{i:\lambda_i>t\sqrt n\},\qquad t\ge0,
\]
whose graph is, up to sign, the boundary of the ordinary (unshifted) diagram of $\lambda$ scaled by $1/\sqrt n$.
Let $\Omega(u)=\frac2\pi\big(u\arcsin\frac u2+\sqrt{4-u^2}\big)$ for $|u|\le2$ and $\Omega(u)=|u|$ for $|u|\ge2$ be the Logan--Shepp--Vershik--Kerov curve \cite{LS,VK77}, and
\[
  F_\infty(t)=\tfrac1{\sqrt2}\big(\Omega(\tfrac t{\sqrt2})-\tfrac t{\sqrt2}\big)\quad(0\le t\le2\sqrt2),\qquad F_\infty(t)=0\quad(t\ge2\sqrt2).
\]
Thus $F_\infty(0)=2\sqrt2/\pi\approx0.900$, and $F_\infty'(t)=-\frac12+\frac1\pi\arcsin\frac{t}{2\sqrt2}$.

\subsection{Maximal projective degree}
The partitions of $n$ with the largest number $f^\lambda$ of standard Young tableaux have the Logan--Shepp--Vershik--Kerov limit shape \cite{VK85}; see also \cite{LS}.
Bernstein, Henke and Regev \cite{BHR} studied the analogous problem for $g_\lambda$. They solved it for strict partitions with a bounded number of parts, and for the
unrestricted problem they made the following conjecture \cite[Conj.~8.2]{BHR}: the limit shape of the $\lambda\in SP_n$ maximizing $2^{n-\ell(\lambda)}g_\lambda^2$ (``and possibly maximizing $g_\lambda$'')
is bounded by the axes and the curve
\begin{equation}\label{eq:BHRcurve}
  x=2\sqrt2\cos\Theta,\qquad y=\tfrac{2\sqrt2}{\pi}(\Theta\cos\Theta-\sin\Theta),\qquad 0\le\Theta\le\tfrac\pi2 ,
\end{equation}
in the coordinates of the ordinary diagram of $\lambda$ scaled by $1/\sqrt n$. This curve is the graph of $-F_\infty$: both join $(0,-2\sqrt2/\pi)$ to $(2\sqrt2,0)$, and
along \eqref{eq:BHRcurve} one has $dy/dx=\Theta/\pi$, while $F_\infty'(2\sqrt2\cos\Theta)=-\frac12+\frac1\pi(\frac\pi2-\Theta)=-\frac\Theta\pi$.
Bernstein \cite{Be} computed the maximizers of $g_\lambda$ for $n\le100$, and for $n\le220$ under a further conjecture, and found them consistent with this prediction.

\begin{theorem}\label{thm:max}
Let $\beta>0$, $\gamma\in\mathbb R$ and $C\ge0$. Suppose that $\lambda^{(n)}\in SP_n$ satisfies
\[
  g_{\lambda^{(n)}}^{\beta}c_{\lambda^{(n)}}^{\gamma}\ \ge\ e^{-C\sqrt n}\,\max_{\mu\in SP_n}g_\mu^\beta c_\mu^\gamma
\]
for every $n$. Then $\sup_{t\ge0}|F_{\lambda^{(n)}}(t)-F_\infty(t)|\to0$ as $n\to\infty$. In particular this holds when $\lambda^{(n)}$ maximizes
\begin{enumerate}
\item[(a)] $2^{n-\ell(\lambda)}g_\lambda^2$, which is Conjecture~8.2 of \cite{BHR};
\item[(b)] $g_\lambda$, which is the ``possibly'' part of that conjecture;
\item[(c)] the degree $2^{\lfloor(n-\ell(\lambda))/2\rfloor}g_\lambda$ of the irreducible spin characters of the symmetric group $S_n$ indexed by $\lambda$.
\end{enumerate}
\end{theorem}

For (c): the irreducible spin characters of $S_n$ are indexed by $\lambda\in SP_n$, one for each $\lambda$ with $n-\ell(\lambda)$ even and two associate ones for each $\lambda$ with $n-\ell(\lambda)$ odd,
of degree $2^{\lfloor(n-\ell(\lambda))/2\rfloor}g_\lambda$ \cite{St}. Since $2^{\lfloor(n-\ell)/2\rfloor}g_\lambda\le g_\lambda c_\lambda^{1/2}\le\sqrt2\cdot2^{\lfloor(n-\ell)/2\rfloor}g_\lambda$, a maximizer of the spin degree
satisfies $g_\lambda c_\lambda^{1/2}\ge\max_\mu g_\mu c_\mu^{1/2}/\sqrt2$, hence the hypothesis with $\beta=1$, $\gamma=\frac12$ and $C=\log2$ (as $e^{-\sqrt n\log2}\le\frac12$ for $n\ge1$).

The theorem controls the overall shape. It implies $\ell(\lambda^{(n)})/\sqrt n\to2\sqrt2/\pi$ and $\liminf\lambda^{(n)}_1/\sqrt n\ge2\sqrt2$, but it does not give $\lambda^{(n)}_1/\sqrt n\to2\sqrt2$.

\subsection{Random shifted diagrams}
For $\beta\ge0$ and $\gamma\in\mathbb R$ let $\mathbb P^{(\beta,\gamma)}_n(\lambda)=g_\lambda^\beta c_\lambda^\gamma/\sum_{\mu\in SP_n}g_\mu^\beta c_\mu^\gamma$. Problem~5 of Worley's notebook \cite{W}
asks for the limit shapes under the six weightings $(\beta,\gamma)\in\{0,1,2\}\times\{0,1\}$, that is, $1$, $c$, $g$, $gc$, $g^2$, $g^2c$; the last is the shifted Plancherel measure.

\begin{theorem}\label{thm:random}
Under $\mathbb P^{(\beta,\gamma)}_n$, $\sup_{t\ge0}|F_\lambda(t)-F^{(\beta,\gamma)}(t)|\to0$ in probability, where
\begin{enumerate}
\item[(i)] $F^{(\beta,\gamma)}=F_\infty$ whenever $\beta>0$; in particular for $g$, $g^2$, $gc$, $g^2c$;
\item[(ii)] $F^{(0,0)}(t)=\frac1s\log\big(1+e^{-st}\big)$ with $s=\pi/\sqrt{12}$;
\item[(iii)] $F^{(0,1)}(t)=\frac1s\log\big(1+\tfrac12e^{-st}\big)$ with $s^2=-\mathrm{Li}_2(-\tfrac12)=\sum_{k\ge1}\frac{(-1)^{k-1}}{k^22^k}$, so $s\approx0.6696$.
\end{enumerate}
\end{theorem}

In particular $\ell(\lambda)/\sqrt n$ converges in probability to $2\sqrt2/\pi\approx0.900$, $\log2/s\approx0.764$ and $\log\frac32/s\approx0.605$ in the three cases.
In cases (ii) and (iii) the limit curves have unbounded support.

\begin{remark}[Prior work]\label{rem:prior}
Cases (ii) and (iii) are the instances $\rho=1$ and $\rho=\frac12$ of Example~6.2 (strict partitions weighted by $\rho^{\ell(\lambda)}$) in Bogachev's theorem on multiplicative
ensembles \cite[Thm.~1.1]{B}, because $c_\lambda=2^n\cdot2^{-\ell(\lambda)}$. Bogachev verifies the hypotheses of his theorem in that example for all $0<\rho\le1$ and obtains the limit shape
$\gamma^{-1}\log(1+\rho e^{-\gamma x})$ with $\gamma^2=-\mathrm{Li}_2(-\rho)$ \cite[(6.34)--(6.35)]{B}; since this is finite at $x=0$, the convergence is uniform on $x\ge0$ \cite[Remark~1.2]{B}.
(His diagram function counts parts $\ge x\sqrt n$ rather than $>x\sqrt n$; for strict partitions the difference is at most $1/\sqrt n$.) Case (ii) is due to Vershik \cite{V}.

In case (i), the shifted Plancherel measure $g^2c$ is also known. Ivanov \cite{Iv} proved convergence of moments for the doubled diagram and a central limit theorem,
De Stavola \cite[Thm.~4.24]{DS} deduced uniform convergence, and Matsumoto and \'Sniady \cite[\S6.1]{MS} recovered it from a general law of large numbers for shifted diagrams; Hora \cite{Ho} studies a dynamical version.
Those proofs use the representation theory of the spin symmetric groups. We are not aware of earlier published results for $g$, $g^2$ or $gc$, nor of a proof of Conjecture~8.2 of \cite{BHR}.

Lemma~\ref{lem:double} below is due to Bernstein, Henke and Regev \cite[Prop.~7.1]{BHR}, and their Section~8 proposes exactly the reduction used here. They expected that
maximizing $f^\Lambda$ over doubled diagrams $\Lambda$ should be asymptotically the same as maximizing it over all diagrams; the hook-integral estimates make this precise.
\end{remark}

\begin{remark}
In the unshifted setting the weightings $f^\lambda$ and $(f^\lambda)^2$ both give the Logan--Shepp--Vershik--Kerov shape, but the uniform weighting gives the
Temperley--Vershik shape $e^{-\pi x/\sqrt6}+e^{-\pi y/\sqrt6}=1$ \cite{V}. In both settings the dividing line is whether the number of tableaux enters the weight:
a power of $g_\lambda$ varies by factors $e^{\Theta(n)}$ between shapes, whereas the number of shapes and the factor $c_\lambda/2^n$ only contribute $e^{O(\sqrt n)}$.
\end{remark}

\section{The doubled diagram}

For $\lambda\in SP_n$ with $\ell$ parts, let $D(\lambda)$ be the ordinary Young diagram with Frobenius coordinates
$(\lambda_1,\dots,\lambda_\ell\mid\lambda_1-1,\dots,\lambda_\ell-1)$; it has $2n$ cells. Its cells strictly to the right of the main diagonal form a translate of the shifted
diagram of $\lambda$, row $i$ containing $\lambda_i$ of them. The first row of $D(\lambda)$ has $\lambda_1+1$ cells and its first column has $\lambda_1$ cells.

\begin{lemma}[{\cite[Prop.~7.1]{BHR}}]\label{lem:double}
$f^{D(\lambda)}=2^{-\ell(\lambda)}\binom{2n}{n}g_\lambda^2$.
\end{lemma}

\begin{proof}
Bernstein, Henke and Regev compare hook lengths. Here is a short alternative. For a diagram with Frobenius coordinates $(a_1,\dots,a_d\mid b_1,\dots,b_d)$, apply the exponential
specialisation $s_\mu\mapsto f^\mu/|\mu|!$ to the Giambelli identity $s_{(a\mid b)}=\det[s_{(a_i\mid b_j)}]$. Since a hook $(a\mid b)$ has $\binom{a+b}{a}$ standard tableaux, this gives
$f^{(a\mid b)}/|(a\mid b)|!=\det\big[1/((a_i+b_j+1)\,a_i!\,b_j!)\big]$, and Cauchy's determinant evaluates it:
\[
  \frac{f^{(a\mid b)}}{|(a\mid b)|!}=\frac{\prod_{i<j}(a_i-a_j)(b_i-b_j)}{\prod_i a_i!\,b_i!\ \prod_{i,j}(a_i+b_j+1)} .
\]
With $a_i=\lambda_i$ and $b_i=\lambda_i-1$ we get $a_i+b_j+1=\lambda_i+\lambda_j$, and $\prod_{i,j}(\lambda_i+\lambda_j)=\prod_i2\lambda_i\prod_{i<j}(\lambda_i+\lambda_j)^2$. Hence
\[
  \frac{f^{D(\lambda)}}{(2n)!}=2^{-\ell}\Big(\frac{1}{\prod_i\lambda_i!}\prod_{i<j}\frac{\lambda_i-\lambda_j}{\lambda_i+\lambda_j}\Big)^2=2^{-\ell}\Big(\frac{g_\lambda}{n!}\Big)^2. \qedhere
\]
\end{proof}

Fix $\beta>0$ and $\gamma$, put $m=2n$ and $\kappa=\frac\beta2-\gamma$, and define $w(\lambda)=(f^{D(\lambda)})^{\beta/2}\,2^{\kappa\ell(\lambda)}$. By Lemma~\ref{lem:double},
\begin{equation}\label{eq:weight}
  g_\lambda^\beta c_\lambda^\gamma=\Big(\tbinom{2n}{n}^{-1}\Big)^{\beta/2}2^{\gamma n}\,w(\lambda),
\end{equation}
so $w$ is proportional to $g^\beta c^\gamma$ on $SP_n$. Moreover, Schur's identity and Lemma~\ref{lem:double} give
\begin{equation}\label{eq:sum}
  \sum_{\lambda\in SP_n}f^{D(\lambda)}=\binom{2n}{n}2^{-n}\sum_{\lambda\in SP_n}c_\lambda g_\lambda^2=\frac{(2n)!}{2^n\,n!}\ \ge\ \frac{\sqrt{m!}}{\sqrt{m+1}},
\end{equation}
because $\binom{2n}{n}\ge4^n/(2n+1)$.

\begin{lemma}[profile of the doubled diagram]\label{lem:profile}
Draw $D(\lambda)$ in Russian coordinates $u=\text{column}-\text{row}$, $v=\text{column}+\text{row}$ (each cell a square of side $\sqrt2$), and let $\omega_\lambda$ be its upper boundary,
rescaled by $1/\sqrt{m}$ in both coordinates; thus $\omega_\lambda$ is $1$-Lipschitz and $\omega_\lambda(u)=|u|$ for large $|u|$. For every integer $k\ge1$,
$\#\{i:\lambda_i\ge k\}=\frac{\sqrt{m}}2\big(\omega_\lambda(\tfrac k{\sqrt{m}})-\tfrac k{\sqrt{m}}\big)$. Consequently
\[
  \sup_{t\ge0}\big|F_\lambda(t)-\tfrac1{\sqrt2}\big(\omega_\lambda(\tfrac t{\sqrt2})-\tfrac t{\sqrt2}\big)\big|\le\frac{2}{\sqrt n},\qquad\text{so}\qquad
  \sup_{t\ge0}|F_\lambda(t)-F_\infty(t)|\le\frac{\|\omega_\lambda-\Omega\|_\infty}{\sqrt2}+\frac2{\sqrt n}.
\]
\end{lemma}

\begin{proof}
For $k\ge1$ the cells of $D(\lambda)$ with $\text{column}-\text{row}=k$ are $(r,r+k)$, $1\le r\le N_k$, where $N_k=\#\{i:\lambda_i\ge k\}$, because a cell right of the diagonal
lies in the arm of a diagonal cell. So the boundary crosses the line $u=k$ at $v=2N_k+k$, which is the first claim. For $t\ge0$ we have $F_\lambda(t)=N_k/\sqrt n$ with
$k=\lfloor t\sqrt n\rfloor+1$, so $|k/\sqrt m-t/\sqrt2|\le1/\sqrt m$, and the Lipschitz property gives the bound. The second inequality follows because $\Omega(u)=u$ for $u\ge2$.
\end{proof}

\section{The hook-integral estimate}

We use the asymptotics of Logan--Shepp and Vershik--Kerov \cite{LS,VK77,VK85} in the form given by Romik \cite[\S\S1.12--1.17]{R} (numbering of the author's 2014 manuscript).
For a partition $\Lambda$ of $m$ let $\psi_\Lambda(u)=\omega_\Lambda(\sqrt2u)/\sqrt2$, where $\omega_\Lambda$ is the Russian boundary of $\Lambda$ scaled by $1/\sqrt m$ as in Lemma~\ref{lem:profile};
this is the boundary in Romik's rotated coordinates. Put $\Omega_R(u)=\Omega(\sqrt2u)/\sqrt2$. Romik defines a quadratic functional $Q$, positive definite on compactly supported Lipschitz
functions, and a functional $J$ (twice the hook integral), and proves:
\begin{enumerate}
\item[(R1)] uniformly over all partitions $\Lambda$ of $m$,
$(f^\Lambda)^2/m!=\exp\big(-m(1+J(\psi_\Lambda-|u|))+O(\sqrt m\log m)\big)$ \cite[Thm.~1.14 and (1.31)]{R};
\item[(R2)] $J(h)\ge J(h_0)+Q(h-h_0)$ for every $h$ in his class $\mathcal H$, where $h_0=\Omega_R-|u|$ and $J(h_0)=-1$ \cite[Thms.~1.16, 1.18, 1.19]{R};
the class $\mathcal H$ contains $\psi_\Lambda-|u|$ for every partition $\Lambda$;
\item[(R3)] for $A,L>0$ there is $C_{A,L}$ with $\|h\|_\infty\le C_{A,L}\,Q(h)^{1/4}$ for every $L$-Lipschitz $h$ supported in $[-A,A]$ \cite[Lemma~1.21]{R}.
\end{enumerate}
Combining (R1) and (R2): uniformly over all partitions $\Lambda$ of $m$,
\begin{equation}\label{eq:quad}
  f^\Lambda\le\sqrt{m!}\,\exp\big(-\tfrac m2\,Q(\psi_\Lambda-\Omega_R)+O(\sqrt m\log m)\big).
\end{equation}
We also use the first-moment bound for increasing subsequences. Among the permutations of $m$, at most $\binom mL^2(m-L)!$ have an increasing subsequence of length $L$.
By the Robinson--Schensted correspondence, $\sum_{\Lambda_1\ge L}(f^\Lambda)^2$ is the number of such permutations, so for each $\Lambda$ with $\Lambda_1\ge L$
\begin{equation}\label{eq:lis}
  \frac{(f^\Lambda)^2}{m!}\le\frac{\binom mL}{L!}\le\frac{m^L}{L!^2}\le\Big(\frac{e^2m}{L^2}\Big)^L .
\end{equation}
Finally, the number $q(n)$ of strict partitions of $n$ is at most the number $p(n)$ of all partitions, and $p(n)\le e^{\pi\sqrt{2n/3}}$. To see this, take $x=e^{-s}$; then
$p(n)x^n\le\prod_k(1-x^k)^{-1}=\exp\sum_{j\ge1}\frac{x^j}{j(1-x^j)}\le\exp\frac{\pi^2}{6s}$, using $1-x^j\ge j x^{j-1}(1-x)$ and $x/(1-x)\le1/s$, and choose $s=\pi/\sqrt{6n}$.

\begin{proposition}\label{prop:key}
Let $\beta>0$, $\gamma\in\mathbb R$, $\varepsilon>0$ and $C'>0$, and let $B_n(\varepsilon)=\{\lambda\in SP_n:\|\omega_\lambda-\Omega\|_\infty\ge\varepsilon\}$. For all large $n$,
\[
  \max_{\lambda\in B_n(\varepsilon)}w(\lambda)\le(\sqrt{m!})^{\beta/2}\,e^{-C'\sqrt n},\qquad\text{whereas}\qquad \max_{\lambda\in SP_n}w(\lambda)\ge(\sqrt{m!})^{\beta/2}\,e^{-C_0\sqrt n},
\]
where $C_0$ depends only on $\beta$ and $\gamma$.
\end{proposition}

\begin{proof}
Since $\ell(\lambda)\le\sqrt{2n}$, we have $2^{\kappa\ell(\lambda)}\in[e^{-a\sqrt n},e^{a\sqrt n}]$ with $a=\sqrt2|\kappa|\log2$.

\emph{Lower bound.} By \eqref{eq:sum} some $\lambda_0\in SP_n$ has $f^{D(\lambda_0)}\ge\sqrt{m!}/(q(n)\sqrt{m+1})$. Hence $w(\lambda_0)\ge(\sqrt{m!})^{\beta/2}e^{-C_0\sqrt n}$ for large $n$, with
$C_0=\frac\beta2\pi\sqrt{2/3}+a+1$.

\emph{Long first row.} Choose $K\ge2e$ so large that $\frac{\beta K}{4}\log\frac{K^2}{2e^2}\ge C'+a+1$. If $\lambda_1\ge K\sqrt n$ then $D(\lambda)_1\ge L:=\lceil K\sqrt n\rceil$,
and \eqref{eq:lis} with $m=2n$ gives $f^{D(\lambda)}\le\sqrt{m!}\,(2e^2/K^2)^{K\sqrt n/2}$. Therefore $w(\lambda)\le(\sqrt{m!})^{\beta/2}e^{-(C'+1)\sqrt n}$.

\emph{Bulk.} Let $\lambda\in B_n(\varepsilon)$ with $\lambda_1<K\sqrt n$. The first row and column of $D(\lambda)$ have at most $K\sqrt n+1$ cells.
So $h=\psi_{D(\lambda)}-\Omega_R$ is $2$-Lipschitz and supported in $[-A,A]$ with $A=K+2$. Also $\|h\|_\infty=\|\omega_\lambda-\Omega\|_\infty/\sqrt2\ge\varepsilon/\sqrt2$. By (R3), $Q(h)\ge\eta:=(\varepsilon/(\sqrt2C_{A,2}))^4>0$, and by \eqref{eq:quad}
$f^{D(\lambda)}\le\sqrt{m!}\,e^{-n\eta+O(\sqrt n\log n)}$. Hence $w(\lambda)\le(\sqrt{m!})^{\beta/2}e^{-\beta n\eta/2+O(\sqrt n\log n)}$, which is at most $(\sqrt{m!})^{\beta/2}e^{-C'\sqrt n}$ for large $n$.
\end{proof}

\section{Proofs of the theorems}

\begin{proof}[Proof of Theorem~\ref{thm:max}]
By \eqref{eq:weight} and Proposition~\ref{prop:key}, the hypothesis gives
\[w(\lambda^{(n)})\ge e^{-C\sqrt n}\max_\mu w(\mu)\ge(\sqrt{m!})^{\beta/2}e^{-(C+C_0)\sqrt n}.\] Fix $\varepsilon>0$ and apply Proposition~\ref{prop:key}
with $C'=C+C_0+1$: for large $n$, $\lambda^{(n)}\notin B_n(\varepsilon)$, that is, $\|\omega_{\lambda^{(n)}}-\Omega\|_\infty<\varepsilon$. Lemma~\ref{lem:profile} completes the proof.
Cases (a) and (b) are $(\beta,\gamma)=(2,1)$ and $(1,0)$ with $C=0$, and case (c) was explained after the statement.
\end{proof}

\begin{proof}[Proof of Theorem~\ref{thm:random}]
Case (i): let $\beta>0$ and $\varepsilon>0$. By \eqref{eq:weight}, Proposition~\ref{prop:key} with $C'=C_0+\pi\sqrt{2/3}+1$, and $q(n)\le e^{\pi\sqrt{2n/3}}$,
\[
  \mathbb P^{(\beta,\gamma)}_n\big(B_n(\varepsilon)\big)=\frac{\sum_{\lambda\in B_n(\varepsilon)}w(\lambda)}{\sum_{\lambda\in SP_n}w(\lambda)}\le\frac{q(n)\,(\sqrt{m!})^{\beta/2}e^{-C'\sqrt n}}{(\sqrt{m!})^{\beta/2}e^{-C_0\sqrt n}}\le e^{-\sqrt n}
\]
for large $n$, and Lemma~\ref{lem:profile} completes the proof. Cases (ii) and (iii) are Bogachev's theorem, as explained in Remark~\ref{rem:prior}.
\end{proof}

\begin{remark}
The same proof shows that every $\lambda\in SP_n$ with $g_\lambda^\beta c_\lambda^\gamma\ge e^{-o(n)}\max_\mu g_\mu^\beta c_\mu^\gamma$ and $\lambda_1\le K\sqrt n$, for a fixed $K$, is close to the limit shape.
For $\beta=2$, $\gamma=1$ the weight $w$ equals $f^{D(\lambda)}$, so the shifted Plancherel measure is the measure on shapes of uniformly random standard Young tableaux with $2n$ cells,
conditioned on the shape being a doubled diagram.
\end{remark}

\section{Numerical evidence}

The ancillary scripts reproduce all numbers in this section: \texttt{maxshape.py} (maximizers), \texttt{shapes.py} (exact expectations) and \texttt{doubling.py}, which checks Lemma~\ref{lem:double} for $n=6,9,12$.

\emph{Maximizers.} For $n\le100$ we found the maximizers of $g_\lambda$ and of $2^{-\ell(\lambda)}g_\lambda^2$ by exhaustive search. For $n=100$ both equal
$(24,20,16,13,10,8,5,3,1)$, in agreement with \cite{Be}. The two maximizers differ for $16$ values of $n\le95$; in each case the maximizer of $g_\lambda$ has one more row, which is the
direction favoured by the factor $2^{\kappa\ell}$ ($\kappa=\frac12$ for $g$, $\kappa=0$ for $2^{n-\ell}g^2$). For larger $n$ we used steepest ascent over single-cell moves, started near the limit shape;
these values are therefore local maxima. At $n=220$ the search returns $(37,32,28,24,21,18,16,13,11,8,6,4,2)$ for both functions, the partition that Bernstein obtained conditionally on
his Conjecture~9 \cite{Be}. The distance $d_n=\sup_{t\ge0}|F_{\lambda^{(n)}}(t)-F_\infty(t)|$ for the maximizer of $g_\lambda$ is:
\begin{center}
\begin{tabular}{lccccccc}
$n$ & 60 & 100 & 220 & 500 & 1000 & 2000 & 4000\\\hline
$d_n$ & 0.085 & 0.064 & 0.046 & 0.038 & 0.023 & 0.016 & 0.012\\
$\ell/\sqrt n$ & 0.904 & 0.900 & 0.876 & 0.894 & 0.885 & 0.894 & 0.901\\
$\lambda_1/\sqrt n$ & 2.32 & 2.40 & 2.49 & 2.50 & 2.59 & 2.66 & 2.69
\end{tabular}
\end{center}
The distance decays roughly like $0.7/\sqrt n$, while the first row approaches $2\sqrt2\approx2.83$ slowly.

\emph{Random diagrams.} We computed the exact expectations of $F_\lambda(t)$ over all $2\,194\,432$ strict partitions of $n=120$:
\begin{center}
\begin{tabular}{lcccccc}
$t$ & $0$ & $0.5$ & $1$ & $1.5$ & $2$ & $2.5$\\\hline
$g$ & 0.890 & 0.662 & 0.469 & 0.275 & 0.145 & 0.034\\
$g^2$ & 0.899 & 0.665 & 0.470 & 0.275 & 0.144 & 0.024\\
$gc$ & 0.857 & 0.656 & 0.470 & 0.280 & 0.152 & 0.040\\
$g^2c$ & 0.879 & 0.662 & 0.471 & 0.277 & 0.148 & 0.027\\
limit (i) & 0.900 & 0.664 & 0.457 & 0.280 & 0.137 & 0.034\\\hline
$1$ & 0.762 & 0.560 & 0.399 & 0.257 & 0.172 & 0.104\\
limit (ii) & 0.764 & 0.542 & 0.374 & 0.252 & 0.167 & 0.109\\\hline
$c$ & 0.612 & 0.476 & 0.365 & 0.261 & 0.194 & 0.133\\
limit (iii) & 0.605 & 0.457 & 0.340 & 0.251 & 0.184 & 0.134
\end{tabular}
\end{center}
Every entry is within $0.045$ of its limit, which is less than half the lattice spacing $1/\sqrt{120}\approx0.091$ of $F_\lambda$. The largest deviations are at $t=0$ for $gc$ and $g^2c$.
They reflect the factor $2^{\kappa\ell}$, which favours more rows when $\kappa>0$; here $\kappa=\frac12,1,-\frac12,0$ for $g,g^2,gc,g^2c$, matching the order of the values at $t=0$.

\section*{Use of AI tools}
This work was carried out with assistance from a large language model. It was used to assist in checking for errors, drafting and executing the scripts in the ancillary files, and verifying compliance with publication standards. All mathematical results, proofs, and conclusions were independently verified by the author, who takes full responsibility for the content of the paper.

\end{document}